\documentclass[letterpaper,10pt,conference]{IEEEtran}
\IEEEoverridecommandlockouts

\usepackage{amsmath,amssymb,amsthm}
\usepackage{graphicx}
\usepackage{cite}
\usepackage{booktabs}

\newtheorem{theorem}{Theorem}
\newtheorem{proposition}{Proposition}
\newtheorem{lemma}{Lemma}
\theoremstyle{remark}
\newtheorem{remark}{Remark}

\newcommand{\R}{\mathbb{R}}
\newcommand{\one}{\mathbf{1}}
\renewcommand{\Re}{\operatorname{Re}}
\renewcommand{\Im}{\operatorname{Im}}
\newcommand{\Hodd}{H_{\mathrm{odd}}}
\newcommand{\Heven}{H_{\mathrm{even}}}

\newcommand{\swFeas}{74}
\newcommand{\swTot}{84}

\newcommand{\swTop}{63}
\newcommand{\swFull}{27}
\newcommand{\swAnyNon}{38}

\newcommand{\swEdgeN}{20}
\newcommand{\swEdgeMed}{46}
\newcommand{\swMidMed}{98}

\newcommand{\blOther}{62}
\newcommand{\blMarg}{6}
\newcommand{\blMargUnl}{58}

\newcommand{\blMeets}{6}

\newcommand{\blMedLP}{66}

\newcommand{\blMedSel}{93}

\newcommand{\blBetter}{57}
\newcommand{\blWorse}{10}

\newcommand{\blCostMed}{2.21}

\newcommand{\mainSelPlus}{42}
\newcommand{\mainSelMinus}{58}
\newcommand{\mainLPtarget}{99}

\newcommand{\mainLPcost}{13}
\newcommand{\shapeResid}{0.98}
\newcommand{\shapeEig}{$-4.3\times10^{-3}$}

\newcommand{\robRatio}{0.41}
\newcommand{\robRate}{0.1999}

\title{\LARGE \bf Selective Synthesis of Twisted States in Circulant Oscillator Networks}

\author{Mostafa Khosravi Farsani%
\thanks{M. Khosravi Farsani is with the University of Alberta, Edmonton, AB, Canada (e-mail: khosravi@ualberta.ca).}}

\begin{document}
\maketitle
\thispagestyle{empty}
\pagestyle{empty}

\begin{abstract}
How should the static weights of a circulant oscillator network be chosen so that a prescribed twisted state and its mirror image are stable and every other twisted state is unstable? We answer it for a general coupling function. Classically, the frequency of a twisted state and the real parts of its Jacobian eigenvalues are linear in the weights, and they are the same for the state and its mirror image, so the target is always a mirror pair. We ask the target pair to rotate at a prescribed frequency with a prescribed decay margin, and every other uniform twisted state to have an eigenvalue with real part at least a prescribed positive threshold. A mixed-integer linear program solves this margin-separated problem exactly. Selection can fail. With nonnegative weights and attractive coupling only the in-phase state can be selected, and first-harmonic coupling selects no twisted state at interaction range one on rings of 6 or more oscillators, nor at range two on even rings of 12 or more. Under a sign condition, nonnegative weights also cap the margin at a multiple of the frequency shift. The selected state survives constant frequency heterogeneity up to an explicit radius. On rings of 12 to 30 oscillators, \swFeas{} of the \swTot{} targets could be selected. From the same initial conditions the designs reached the target pair in a median of \blMedSel\% of runs, compared with \blMedLP\% for a linear program that constrains only the target. Most of the designs' other runs ended in nonuniform states.
\end{abstract}

\section{Introduction}
A ring of 20 identical phase oscillators, each coupled sinusoidally to its two nearest neighbours, has nine stable phase locked states: the in-phase state and the twisted states with $k=\pm1,\dots,\pm4$. In a twisted state the phase advances by the same amount $q=2\pi k/n$ from oscillator to oscillator so you have a wave travelling around the ring. For this particular coupling the twisted states are stable for $|q|<\pi/2$~\cite{WileyStrogatzGirvan2006}. Such waves are known to exist in central pattern generators~\cite{Ijspeert2008}, in the cyclic motion of groups of vehicles~\cite{Sepulchre2008} and in neural tissue~\cite{KazanciErmentrout2007}. The existence and linear stability of the twisted states is well established in the literature~\cite{Ermentrout1992,WileyStrogatzGirvan2006,Girnyk2012,MedvedevTang2015,Delabays2016} and there are a number of surveys of phase oscillator networks~\cite{Kuramoto1984,DorflerBullo2014}. The particular wave that the ring will end up in is determined by its initial condition and the basins of these states have been measured and analysed in~\cite{WileyStrogatzGirvan2006,Delabays2017,ZhangStrogatz2021}.

One way to favour a particular wave is to alter the coupling. Ermentrout and Kopell demonstrated that inhibition over longer distances leads to stable patterns in chains of oscillators~\cite{ErmentroutKopell1994}, and Kazanci and Ermentrout showed that the same effect can be achieved in arrays by combining electrical and chemical synapses~\cite{KazanciErmentrout2007}. In the lab, Kiss et al.~\cite{Kiss2007} were able to get sequential patterns in electrochemical oscillators by engineering the coupling, and Orosz et al.~\cite{Orosz2009} provided a recipe for coupling functions which will produce the desired dynamics in globally coupled networks. Sepulchre et al.~\cite{Sepulchre2008,Sepulchre2007} used potentials made up of several harmonics to stabilise symmetric configurations of planar collective motion. The oscillators themselves can also be manipulated: Kim and Kori~\cite{KimKori2025} use switched frequency heterogeneity to determine which state a ring will end up in and Yagasaki~\cite{Yagasaki2026} can control twisted states via feedback. Pouradier Duteil et al.~\cite{PouradierDuteil2026} showed that twisted states will rotate when directed circulant weights are used.

The network structure can also be optimised. Fazlyab et al.~\cite{Fazlyab2017} treated the selection of weights for phase cohesive synchronisation as an optimization problem, Townsend et al.~\cite{Townsend2020} constructed networks that were dense and failed to synchronize and networks that were sparse and did synchronise. Yoneda et al.~\cite{Yoneda2021} asked how dense a circulant network must be in order to guarantee in-phase synchronization. In Sec.~IV of~\cite{Yoneda2021} they formulate an integer program over the binary circulant edge indicators for the sinusoidal Kuramoto model which maintains one prescribed twisted state linearly stable and uses as many edges as possible. The program is based on the fact that the eigenvalues of a twisted state are linear in the edge variables.

We use the same linearity for a general coupling function $H$. Once $H$ is split into its odd and even parts the frequency of a twisted state is linear in the weights via the even part and the real parts of its Jacobian eigenvalues are linear in the weights via the odd part~\cite{Ermentrout1992,MedvedevTang2015}. Our weights are continuous, can be negative and lie in an admissible polytope (e.g. a box). Within this polytope we seek weights which will cause a target mirror pair to rotate at a specified frequency with a specified decay margin whilst all other uniform twisted states have an eigenvalue with positive real part at least $\varepsilon>0$. In~\cite{Yoneda2021} the coupling is identical and positive so the in-phase state is always stable; the use of signed weights enables the in-phase state to be destabilised as well.

Our main tool is a mixed-integer linear program (MILP). It is built on the classical spectral formula of Lemma~\ref{lem:spec} with a standard big-$B$ construction, and Theorem~\ref{thm:milp} shows that it finds suitable weights whenever they exist and returns the ones with the smallest $\ell_1$ norm. Such weights do not always exist, and Proposition~\ref{prop:obstr} collects the cases where they cannot. Non-negative weights with attractive coupling select only the in-phase state. First-harmonic coupling selects no twisted state at range one once the ring has 6 or more oscillators, and none at range two once an even ring has 12 or more. On rings where 4 divides $n$, the state $k=n/4$ is lost as soon as the odd part of $H$ has only odd harmonics. Theorem~\ref{thm:robust} gives an explicit radius for constant frequency heterogeneity, and below it the designed state persists, with bounds on its phase, frequency and decay. When the even part of $H$ keeps one sign at the target, Proposition~\ref{prop:tradeoff} caps the margin of non-negative weights at a constant times the frequency shift. We also turn the problem around: with the weights held fixed, Proposition~\ref{prop:shape} lets the odd and even Fourier coefficients of $H$ be chosen separately. Last, we test the MILP designs against a linear program (LP) that only constrains the target. On rings of 12 to 30 oscillators, started from the same initial conditions, the MILP designs reached the target pair more often for \blBetter{} of the \swFeas{} selectable targets. Non-uniform attractors did show up for \swAnyNon{} of them.

\section{Model, Twisted States and Specification}
Take $n\ge 3$ oscillators on a circulant graph with interaction range $1\le M\le\lfloor (n-1)/2\rfloor$:
\begin{equation}\label{eq:model}
\dot\theta_i=\omega_i+\sum_{m=1}^{M}J_m\big[H(\theta_{i+m}-\theta_i)+H(\theta_{i-m}-\theta_i)\big].
\end{equation}
The vector $J\in\R^M$ holds the weights, and indices run modulo $n$. The coupling function $H\in C^2$ is $2\pi$-periodic with $H(0)=0$. In adjacency terms $a_{ij}=J_m$ whenever $j-i\equiv\pm m\pmod n$, so the coupling matrix is circulant, and binary $J_m$ with $H=\sin$ gives exactly the networks of~\cite{Yoneda2021}. Norms $\|\cdot\|$ are Euclidean (induced, for matrices), $\one=(1,\dots,1)^\top$ and $Q=I-\tfrac1n\one\one^\top$. The condition $H(0)=0$ costs nothing. For a coupling $\widetilde H=H+\widetilde H(0)$, the constant only adds $2\widetilde H(0)\sum_mJ_m$ to each $\omega_i$. With identical $\omega_i=\bar\omega$ our shifts are then counted from $\Omega_{\rm sync}(J)=\bar\omega+2\widetilde H(0)\sum_mJ_m$, the synchronous frequency of the $\widetilde H$-network, which itself moves with $J$. An absolute frequency keeps the problem linear too: in~\eqref{eq:milp}, use $f(q^\star)+2\widetilde H(0)\one$ in place of $f(q^\star)$.

The odd and even parts of $H$ are $\Hodd(\phi)=\tfrac12[H(\phi)-H(-\phi)]$ and $\Heven(\phi)=\tfrac12[H(\phi)+H(-\phi)]$. Let $q_k=2\pi k/n$. The \emph{$k$-twisted state} is $\theta_i(t)=\Omega t+q_k i$. Put $\sigma_\ell=2\pi\ell/n$ and define $f(q),g_\ell(q)\in\R^M$ by $f_m(q)=2\Heven(mq)$ and
\begin{equation}\label{eq:fg}
g_{\ell,m}(q)=2\Hodd'(mq)(1-\cos\sigma_\ell m).
\end{equation}

\begin{lemma}[Frequency and spectrum~\cite{Ermentrout1992,MedvedevTang2015}]\label{lem:spec}
Suppose $\omega_i\equiv\bar\omega$. The $k$-twisted state solves~\eqref{eq:model} with $\Omega=\bar\omega+f(q_k)^\top J$. In the co-rotating frame the linearization is $\dot\eta=C(q_k)\eta$. The matrix $C(q_k)$ is circulant, hence normal, and its eigenvalues $\lambda_\ell$, $\ell=0,\dots,n-1$, satisfy $\lambda_0=0$ (eigenvector $\one$) and
\begin{equation}\label{eq:spec}
\begin{aligned}\Re\lambda_\ell&=-g_\ell(q_k)^\top J,\\ \Im\lambda_\ell&=2\textstyle\sum_{m=1}^M J_m \Heven'(mq_k)\sin(\sigma_\ell m).\end{aligned}
\end{equation}
Also, $g_\ell=g_{n-\ell}$, $f(q_{n-k})=f(q_k)$ and $g_\ell(q_{n-k})=g_\ell(q_k)$.
\end{lemma}
\begin{proof}
Substituting the twisted state into~\eqref{eq:model} yields $\Omega=\bar\omega+\sum_m J_m[H(mq)+H(-mq)]$. In the linearized matrix the $\pm m$ off-diagonals carry $J_mH'(\pm mq)$, so
\begin{equation*}
\lambda_\ell=\textstyle\sum_m J_m[H'(mq)(e^{i\sigma_\ell m}-1)+H'(-mq)(e^{-i\sigma_\ell m}-1)].
\end{equation*}
Since $\Hodd'$ is even and $\Heven'$ is odd, $H'(\pm mq)=\Hodd'(mq)\pm\Heven'(mq)$, which gives~\eqref{eq:spec}. The other identities come from $\cos$, $\Heven$ and $\Hodd'$ being even and $2\pi$-periodic.
\end{proof}

With $L=\lfloor n/2\rfloor$, the \emph{stability margin} of the twisted state is $\rho(J;q)=\min_{1\le\ell\le L}g_\ell(q)^\top J$. If $\rho>0$, the state is locally exponentially stable modulo rotation, that is, linearly stable apart from the zero eigenvalue forced by rotational symmetry. If $\rho<0$, some eigenvalue has positive real part, and for $\rho=0$ the linearization does not decide. By Lemma~\ref{lem:spec}, a twisted state and its mirror image have the same frequency and the same real parts, so twisted states can only be selected in mirror pairs. The target is the pair $\mathcal T^\star=\{k^\star,n-k^\star\}$ (a single index if $k^\star\in\{0,n/2\}$), with $q^\star=q_{k^\star}$.

\emph{Specification.} Given $H$, $n$, $M$, a polytope $\mathcal J\subset\R^M$ of admissible weights, a target $k^\star$, a frequency shift $\nu^\dagger$ and thresholds $\rho,\varepsilon>0$, find $J\in\mathcal J$ such that:
(S1)~the twisted states in $\mathcal T^\star$ rotate at $\Omega^\dagger=\bar\omega+\nu^\dagger$, i.e., $f(q^\star)^\top J=\nu^\dagger$;
(S2)~$\Re\lambda_\ell(q^\star)\le-\rho$ for $\ell=1,\dots,n-1$;
(S3)~every twisted state $k\notin\mathcal T^\star$ has an eigenvalue with $\Re\lambda_\ell(q_k)\ge\varepsilon$.
Section~\ref{sec:robust} quantifies how (S2) persists in the face of heterogeneity.

\section{The Frequency--Margin Trade-off}
Without (S3) the synthesis is an LP. Scaling $J$ by $c>0$ scales both the shift and the margin by $c$, so a margin means little without the shift at which it is reached. The best margin at a given shift $\nu$ is
\begin{equation}\label{eq:rhostar}
\rho^\star(\nu)=\max\{\rho(J;q^\star):\ J\in\mathcal J,\ f(q^\star)^\top J=\nu\}.
\end{equation}

\begin{proposition}[Trade-off]\label{prop:tradeoff}
(a) $J\mapsto\rho(J;q)$ is concave, piecewise linear and positively homogeneous. (b) $\rho^\star$ is concave on its domain, and each value is the optimal value of one LP: maximize $t$ subject to $g_\ell(q^\star)^\top J\ge t$ for all $\ell$, $f(q^\star)^\top J=\nu$, $J\in\mathcal J$. (c) If $\mathcal J\subseteq\R^M_{\ge0}$ and $\Heven(mq^\star)$ is nonzero with the same sign for all $m\le M$, then
\begin{equation}\label{eq:kappa}
\rho^\star(\nu)\le\kappa(q^\star)\,|\nu|,\qquad \kappa(q^\star)=\max_{m\le M}\frac{g_{1,m}(q^\star)}{|f_m(q^\star)|}.
\end{equation}
Under these hypotheses, no twisted state with zero shift can have a positive margin.
\end{proposition}
\begin{proof}
(a) $\rho$ is a minimum of linear functions. (b) The optimal value of a maximization LP is concave in its right-hand side~\cite{BertsimasTsitsiklis1997}. (c) If $J\ge0$ and the $f_m$ share one sign, then $|\nu|=\sum_m|f_m|J_m$, and therefore $\rho\le g_1^\top J=\sum_m (g_{1,m}/|f_m|)\,|f_m|J_m\le\kappa|\nu|$.
\end{proof}

\begin{figure}[t]
\centering\includegraphics[width=0.92\columnwidth]{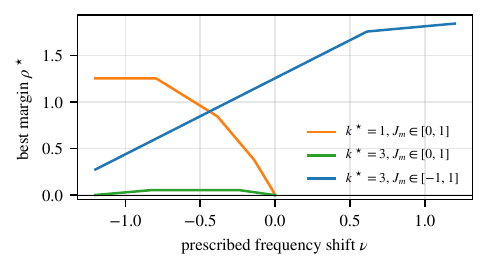}
\caption{Best margin $\rho^\star$ against the prescribed frequency shift $\nu$, from~\eqref{eq:rhostar} ($n=20$, $M=5$, $\alpha=0.3$). Nonnegative weights give zero margin at zero shift, as Proposition~\ref{prop:tradeoff}(c) predicts, while signed weights in $[-1,1]^5$ do not hit this bound.}
\label{fig:tradeoff}
\end{figure}

\begin{remark}\label{rem:tradeoff}
Take $H_\alpha(\phi)=\sin(\phi+\alpha)-\sin\alpha$ with $\alpha\in(0,\pi/2)$. Then $\Heven(\phi)=\sin\alpha(\cos\phi-1)$, and~\eqref{eq:kappa} holds whenever $n\nmid mk^\star$ for all $m\le M$, with $\kappa=\cot\alpha\max_m\cos(mq^\star)(1-\cos\sigma_1m)/(1-\cos mq^\star)$. The sign hypothesis is needed. For $H(\phi)=\sin\phi+(\cos\phi-1)-0.3(\cos2\phi-1)$, $n=12$, $k^\star=1$ and $J=(1,10\sqrt3-17)\ge0$, the two samples of $\Heven$ differ in sign, and this weight vector has zero shift but margin $0.392$. Signed weights also escape the bound (Fig.~\ref{fig:tradeoff}), but a fixed signed polytope still limits which pairs $(\nu,\rho)$ we can reach. Mixed attractive and repulsive coupling occurs in neural arrays where gap junctions compete with inhibitory synapses~\cite{KazanciErmentrout2007}, and Delabays et al.~\cite{Delabays2019} analyse Kuramoto networks with signed weights.
\end{remark}

\section{Selective Synthesis of Twisted States}
A constraint on $\mathcal T^\star$ alone leaves the other twisted states free, and many of them may stay stable~\cite{WileyStrogatzGirvan2006}. So before building the synthesis we look at what (S1)--(S3) cannot do.

\begin{proposition}[Obstructions]\label{prop:obstr}
(a) Attractive coupling protects the in-phase state. If $J\ge0$ and $\Hodd'(0)>0$, a twisted state can have a positive margin only when the in-phase state ($k=0$) has one as well. Selecting a pair with $k^\star\neq0$ therefore needs signed weights or $\Hodd'(0)\le0$.
(b) Zero sum. If $\Hodd$ is a trigonometric polynomial of degree $K$ and $KM<n$, then $\sum_{k=0}^{n-1}\Re\lambda_\ell(q_k)=0$ for each $\ell$.
(c) Nonlocality. Let $\Hodd'(\phi)=c\cos\phi$ with $c\neq0$. For $M=1$ and $n\ge6$, and for $M=2$ and even $n\ge12$, there is no target pair $\mathcal T^\star$ and no $J$ such that $\mathcal T^\star$ has a positive margin and every other twisted state has an eigenvalue with positive real part.
(d) Quarter-turn. If $4\mid n$ and $\Hodd$ has only odd harmonics, then $\lambda_{n/2}(\pi/2)=0$ for all $J\in\R^M$, so the twisted state $k^\star=n/4$ never has a positive margin.
\end{proposition}
\begin{proof}
(a) Here $g_\ell(0)^\top J=2\Hodd'(0)\sum_m J_m(1-\cos\sigma_\ell m)\ge0$. Equality needs $n\mid \ell m$ for every $m$ with $J_m>0$, and such an $\ell$ with $1\le\ell\le n-1$ exists exactly when $d=\gcd(n,\{m:J_m>0\})>1$. In that case $\ell=n/d$ gives $g_\ell(q)^\top J=0$ for every $q$. (b) Write $\Hodd'(\phi)=\sum_{j\le K}ja_j\cos j\phi$. The sum $\sum_k\cos(2\pi jmk/n)$ vanishes unless $n\mid jm$, which cannot happen because $1\le jm\le KM<n$. (c) For $M=1$, $g_\ell(q_k)^\top J=2cJ_1\cos(q_k)(1-\cos\sigma_\ell)$ has the sign of $cJ_1\cos q_k$ for every $\ell$. With $cJ_1>0$, both $k=0$ and the pair $k=\pm1$ are stable. With $cJ_1<0$, every $k$ with $n/4<k\le n/2$ is stable, and $n\ge6$ leaves at least two such integers. For $M=2$, $1-\cos\sigma=2\sin^2\frac\sigma2$ and $1-\cos2\sigma=8\sin^2\frac\sigma2\cos^2\frac\sigma2$ give $g_\ell(q)^\top J=4\sin^2\frac{\pi\ell}n[u\cos q+v\,t_\ell\cos2q]$ with $(u,v)=c(J_1,4J_2)$ and $t_\ell=\cos^2\frac{\pi\ell}n\in[0,\tau]$, $\tau=\cos^2\frac\pi n$, the endpoints being attained for even $n$. The bracket is affine in $t_\ell$, so $q$ has a positive margin if and only if $u\cos q>0$ and $u\cos q+v\tau\cos2q>0$. If $u=0$, then no twisted state has a positive margin. Let $u>0$. If $k^\star=0$, the target margin requires $u+v\tau>0$, and then $q=2\pi/n$ is stable, because $\cos2q>0$ and, if $v<0$, $u\cos q+v\tau\cos2q>|v|\tau(\cos q-\cos2q)>0$. If $k^\star\neq0$, the in-phase state needs an eigenvalue with positive real part, which forces $u+v\tau<0$ and hence $v<0$. Every twisted state with $\pi/4<q<\pi/2$ is then stable, and $q=\pi/2$, when it is a twisted state, has $\lambda_{n/2}=0$. For even $n\ge12$ the interval $(n/8,n/4)$ contains two integers, or one if $4\mid n$; either a competitor then has no eigenvalue with positive real part, or $\mathcal T^\star$ has margin zero. The case $u<0$ is symmetric: replace $q$ by $\pi-q$ and the in-phase state by $k=n/2$. (d) Here $\sigma_{n/2}=\pi$ and $\sin(\pi m)=0$. If $m$ is odd, $\Hodd'(m\pi/2)=\sum_{j\ {\rm odd}}ja_j\cos(jm\pi/2)=0$, and if $m$ is even, $1-\cos(\pi m)=0$. By~\eqref{eq:spec}, $\lambda_{n/2}(\pi/2)=0$.
\end{proof}

Part (b) concerns real parts only. Under its hypotheses, with $k^\star\notin\{0,n/2\}$, decay of $\mathcal T^\star$ at rate $\rho$ in mode $\ell$ forces $\sum_{k\notin\mathcal T^\star}\Re\lambda_\ell(q_k)\ge2\rho$, so in every mode the other twisted states are, on average, pushed toward instability. By part (c), with first-harmonic coupling this push needs interactions beyond second neighbours, in line with the role of long-range coupling in~\cite{ErmentroutKopell1994,KazanciErmentrout2007}. For odd $n$ and $M=2$, an exact scan over the direction of $(J_1,J_2)$ finds a selective design for some $k^\star$ when $n\le13$ but for none with $15\le n\le61$. Part (d) applies to $H_\alpha$, since $\Hodd=\cos\alpha\sin\phi$.

Let $\mathcal C=\{0,\dots,L\}\setminus\mathcal T^\star$ index the other twisted states, which we call competitors. By Lemma~\ref{lem:spec}, every twisted state $k>L$ is the mirror of one in $\{0,\dots,L\}$. Let the box $[\underline J,\overline J]$ contain $\mathcal J$, fix $B\ge\varepsilon+\max_{k\in\mathcal C,\ell\le L}\sum_m|g_{\ell,m}(q_k)|\max(|\underline J_m|,|\overline J_m|)$, and consider
{\small\begin{equation}\label{eq:milp}
\begin{aligned}
\min_{J\in\mathcal J,\, s\in\R^M,\, z} & \textstyle\sum_m s_m\\
\text{s.t.}\ & -s\le J\le s,\quad z\in\{0,1\}^{|\mathcal C|\times L},\\
& g_\ell(q^\star)^\top J\ge\rho,\quad \ell=1,\dots,L,\\
& f(q^\star)^\top J=\nu^\dagger,\\
& g_\ell(q_k)^\top J\le-\varepsilon+B(1-z_{k\ell}),\ k\in\mathcal C,\, \ell\le L,\\
& \textstyle\sum_{\ell=1}^{L}z_{k\ell}\ge1,\quad k\in\mathcal C.
\end{aligned}
\end{equation}}

\begin{theorem}[Selective synthesis]\label{thm:milp}
A weight vector $J\in\mathcal J$ satisfies (S1)--(S3) if and only if $(J,s,z)$ is feasible for~\eqref{eq:milp} for some $s$ and $z$. For such a $J$ and $\omega_i\equiv\bar\omega$, the twisted states in $\mathcal T^\star$ rotate at $\Omega^\dagger$ and are locally exponentially stable modulo rotation with every nontrivial eigenvalue satisfying $\Re\lambda\le-\rho$, and every other twisted state is linearly unstable. The optimal value of~\eqref{eq:milp} is the minimum $\|J\|_1$ over such $J$. The program has $2M$ continuous and $|\mathcal C|L\le n^2/4$ binary variables.
\end{theorem}
\begin{proof}
If $(J,s,z)$ is feasible, then (S2) and (S1) are the second and third constraints, respectively, by Lemma~\ref{lem:spec} and $g_\ell=g_{n-\ell}$. Each $k\in\mathcal C$ has some $\ell$ with $z_{k\ell}=1$, which gives $\Re\lambda_\ell(q_k)\ge\varepsilon$, and twisted states $k>L$ inherit this from their mirrors. Conversely, given $J$ satisfying (S1)--(S3), set $s=|J|$ and, for each $k\in\mathcal C$, $z_{k\ell}=1$ for exactly one $\ell\le L$ with $g_\ell(q_k)^\top J\le-\varepsilon$, which exists by (S3) and $g_\ell=g_{n-\ell}$. A constraint with $z_{k\ell}=0$ reads $g_\ell(q_k)^\top J\le B-\varepsilon$, which holds by the choice of $B$. At an optimum $s=|J|$. Finally, $|\mathcal C|\le L$ and $L^2\le n^2/4$.
\end{proof}

Exactness is relative to the positive thresholds: a competitor whose largest real part is in $[0,\varepsilon)$ violates (S3). Without (S1), the constraints are positively homogeneous in $(J,\rho,\varepsilon)$, so for $\mathcal J=[-1,1]^M$ the program is feasible for some $\rho,\varepsilon>0$ if and only if there exists some $J\in\R^M$ such that $\mathcal T^\star$ has a positive margin and every other twisted state has an eigenvalue with positive real part. Theorem~\ref{thm:milp} covers only uniform twisted states. It does not rule out nonuniform equilibria or non-stationary attractors, and nonuniform attractors do appear in Section~\ref{sec:num}.

\section{Separation in Coupling-Shape Space}
Now we keep $J$ fixed and design $H$ instead, for example by shaping a phase-response curve:
\begin{equation}\label{eq:fourier}
H(\phi)=\textstyle\sum_{j=1}^{K}a_j\sin j\phi+b_j(\cos j\phi-1).
\end{equation}
Here $a$ lies in a bounded polytope $\mathcal A_0\subset\R^K$ and $b$ lies in a polyhedron $\mathcal B_0\subseteq\R^K$.

\begin{proposition}[Shape separation]\label{prop:shape}
For fixed $J$, $-\Re\lambda_\ell(q)=u_\ell(q)^\top a$ and $\Omega-\bar\omega=v(q)^\top b$, where
\begin{equation*}
\begin{aligned}u_{\ell,j}(q)&=2j\textstyle\sum_mJ_m\cos(jmq)(1-\cos\sigma_\ell m),\\ v_j(q)&=2\textstyle\sum_mJ_m(\cos jmq-1).\end{aligned}
\end{equation*}
The set of $(a,b)\in\mathcal A_0\times\mathcal B_0$ satisfying (S1)--(S3) is $\mathcal A\times\mathcal B$, where $\mathcal B=\{b\in\mathcal B_0:v(q^\star)^\top b=\nu^\dagger\}$ and $\mathcal A$ is the set of $a\in\mathcal A_0$ for which~\eqref{eq:milp} is feasible for some $(s,z)$ when $(J,g,\mathcal J)$ is replaced by $(a,u,\mathcal A_0)$ and the frequency constraint is dropped.
\end{proposition}
\begin{proof}
Substitute~\eqref{eq:fourier} into~\eqref{eq:fg} and apply Lemma~\ref{lem:spec}. Only $a$ enters $\Hodd'$ and only $b$ enters $\Heven$, so Theorem~\ref{thm:milp} applies to $a$.
\end{proof}

So $\mathcal A$ is the projection of a mixed-integer set. When $\mathcal B_0=\R^K$, any $\nu^\dagger$ can be reached if $v(q^\star)\neq0$, and only $\nu^\dagger=0$ can be reached if $v(q^\star)=0$. Bounds on $b$ narrow the possible $\nu^\dagger$ further. The split covers only the real parts and the frequency. The coefficients $b$ still change the imaginary parts, $\mu$ and $L_2$ in Theorem~\ref{thm:robust}, and the nonlinear dynamics, so the split says nothing about basins or the persistence radius. In weight space the two specifications stay coupled, as Proposition~\ref{prop:tradeoff} shows.

\section{Persistence under Frequency Heterogeneity}\label{sec:robust}
Let $\omega=\bar\omega\one+\Delta$ with $\Delta\in\R^n$ a constant vector, let $L_2=\sup|H''|$ and $S=\|J\|_1$. For the design $J$, let $C=C(q^\star)$, $\Omega^\dagger=\bar\omega+f(q^\star)^\top J$ and $\mu=\min_{\ell\neq0}|\lambda_\ell(q^\star)|$, so that $\mu\ge\rho$. If $\rho>0$, then the normal matrix $C$ has kernel ${\rm span}\{\one\}$ and maps $\one^\perp$ onto itself. Let $C^+$ be the inverse of this restriction, extended by zero on ${\rm span}\{\one\}$; then $\|C^+\|=1/\mu$.

\begin{theorem}[Explicit persistence]\label{thm:robust}
Let $\rho=\rho(J;q^\star)>0$ and $\|Q\Delta\|<\delta_0:=\rho\mu/(32L_2S)$. Then~\eqref{eq:model} has a phase-locked solution $\theta_i(t)=\Omega_\Delta t+q^\star i+\eta_i$ with $\eta\perp\one$, unique in $\{\eta\perp\one:\|\eta\|\le2\|Q\Delta\|/\mu\}$, such that:
\begin{enumerate}
\item $\|\eta\|\le\tfrac43\|Q\Delta\|/\mu$ and $\|\eta+C^{+}Q\Delta\|\le\tfrac{4L_2S}{\mu}\|\eta\|^2$;
\item $|\Omega_\Delta-\Omega^\dagger-\tfrac1n\one^\top\Delta|\le\tfrac{4L_2S}{\sqrt n}\|\eta\|^2\le\tfrac{64L_2S}{9\sqrt n\,\mu^2}\|Q\Delta\|^2$;
\item the Jacobian at the locked state has a simple eigenvalue $0$ with eigenvector $\one$, and its other eigenvalues satisfy $\Re\lambda<-2\rho/3$, so the state is locally exponentially stable modulo rotation.
\end{enumerate}
\end{theorem}
\begin{proof}
Write $F_i(\theta)=\sum_mJ_m\sum_{s=\pm m}H(\theta_{i+s}-\theta_i)$ and $\theta^\star_i=q^\star i$. Then $F(\theta^\star+\eta)=(\Omega^\dagger-\bar\omega)\one+C\eta+R(\eta)$ with $R_i=\sum_mJ_m\sum_{s}h_s(d_{i,s})$, $d_{i,s}=\eta_{i+s}-\eta_i$ and $h_s(d)=H(sq^\star+d)-H(sq^\star)-H'(sq^\star)d$. Since $|h_s(d)|\le\tfrac{L_2}2d^2$, $|h_s(d)-h_s(d')|\le L_2\max(|d|,|d'|)|d-d'|$ and $\|d_s\|\le 2\|\eta\|$, we have $\|R(\eta)\|\le4L_2S\|\eta\|^2$ and, for $\|\eta\|,\|\eta'\|\le r$, $\|R(\eta)-R(\eta')\|\le8L_2Sr\|\eta-\eta'\|$. A locked state satisfies $(\Omega_\Delta-\Omega^\dagger)\one=\Delta+C\eta+R(\eta)$. The circulant $C$ has zero row and column sums, so $\one^\top C=0$ and $QC=C$. For $\eta\perp\one$ the locked-state equation is therefore equivalent to $\eta=T(\eta):=-C^+Q(\Delta+R(\eta))$, together with its mean component, which defines $\Omega_\Delta$. Let $d=\|Q\Delta\|$ and $r=2d/\mu$. Since $16L_2Sd/\mu^2<\rho/(2\mu)\le\frac12$, for $\|\eta\|\le r$ we get $\|T(\eta)\|\le(d+4L_2Sr^2)/\mu\le r$, and $T$ has Lipschitz constant at most $8L_2Sr/\mu=16L_2Sd/\mu^2<\frac12$. The contraction principle gives existence and uniqueness. Item~1 follows from $\|\eta\|\le d/\mu+(4L_2Sr/\mu)\|\eta\|$ with $4L_2Sr/\mu<\frac14$, and from $\eta+C^+Q\Delta=-C^+QR(\eta)$. Item~2 is the mean component, $\Omega_\Delta-\Omega^\dagger-\tfrac1n\one^\top\Delta=\tfrac1n\one^\top R(\eta)$, with $|\one^\top R|\le\sqrt n\|R\|$. For item~3, the Jacobian at the locked state is $C+E$ with $E_{i,i+s}=J_m[H'(sq^\star+d_{i,s})-H'(sq^\star)]$ for $s=\pm m$ and zero row sums. Bounding its row and column sums gives $\|E\|\le8L_2S\|\eta\|\le\tfrac{32L_2Sd}{3\mu}<\tfrac\rho3$. As $C$ is normal, by the Bauer--Fike theorem~\cite{BauerFike1960} every eigenvalue of $C+tE$, $t\in[0,1]$, lies in the union of the closed disks of radius $\|E\|$ centred at the $\lambda_\ell(q^\star)$. The disk at $\lambda_0=0$ does not intersect the union of the others, as $|\lambda_\ell|\ge\mu\ge\rho>2\|E\|$ for $\ell\neq0$; the other disks may overlap one another. By continuity of the eigenvalues in $t$, the disk at $0$ contains exactly one eigenvalue of $C+tE$, counted with multiplicity, for every $t$, as it does at $t=0$. Since $(C+E)\one=0$, this is the simple eigenvalue $0$. All the other eigenvalues lie within $\|E\|<\rho/3$ of some $\lambda_\ell$ with $\Re\lambda_\ell\le-\rho$. These are the $n-1$ eigenvalues of the map induced on $\R^n/{\rm span}\{\one\}$, which governs stability modulo rotation.
\end{proof}

Every constant in $\delta_0$ is known at design time, and $\delta_0\ge\rho^2/(32L_2S)$ since $\mu\ge\rho$. In our designs $\mu\approx\rho$. The result is local and says nothing about basins.

\section{Numerical Study}\label{sec:num}
Unless otherwise stated, $n=20$, $k^\star=3$ ($q^\star=3\pi/10$), $M=5$, $\mathcal J=[-1,1]^5$, and $H=H_\alpha$ with $\alpha=0.3$ (so shifts are relative to the in-phase state). LPs and MILPs were solved with HiGHS~\cite{HiGHS2018} via SciPy~1.18.1~\cite{SciPy2020} using the default tolerances. Every solve below produced either an optimal solution or a proof of infeasibility, and we recomputed every certificate (margin, shift, $\mu$, competitor eigenvalues) from the full-precision weights. For simulation, $J$ is scaled to $\|J\|_1=1$ (this only rescales time), and~\eqref{eq:model} with $\omega_i\equiv0$ is integrated by RK45 (tolerances $10^{-8}$ relative, $10^{-10}$ absolute) from phases drawn uniformly in $[0,2\pi)^n$, in segments of 50 time units up to 1500. After each segment the state is classified as locked if the spread of instantaneous frequencies is below $10^{-5}$, and as the uniform $w$-twisted state if, in addition, $\max_i|\arg e^{\mathrm i(\theta_{i+1}-\theta_i-q_w)}|<10^{-3}$, where $w$ is the winding number. A run stops when two consecutive classifications agree on a locked state, and runs not locked at time 1500 are reported as unlocked. Networks we compare are run from the same initial conditions. Code to reproduce every number is available from the author.

\emph{Trade-off.} Fig.~\ref{fig:tradeoff} plots $\rho^\star(\nu)$. With $J\ge0$, $\Heven(mq)<0$ forces $\nu\le0$, and $\rho^\star(0)=0$ as~\eqref{eq:kappa} predicts. The bound is achieved for $|\nu|\le|f_1(q^\star)|=0.24$ by weights on $m=1$ alone, and for $k^\star=3$ only $m=1$ has $\Hodd'(mq^\star)>0$, so the best nonnegative margin is $0.055$. The plateau beyond $|\nu|=0.24$ comes from $m=5$: since $5q^\star=3\pi/2$, $\Hodd'(5q^\star)=0$, and $J_5$ shifts the frequency without moving any real part. Signed weights in the same box achieve $\rho^\star(0)=1.26$.

\begin{figure}[t]
\centering\includegraphics[width=\columnwidth]{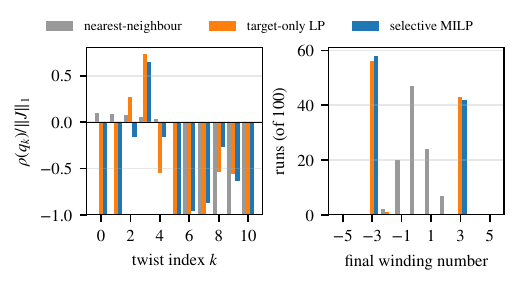}
\caption{Left: normalized margin $\rho(q_k)/\|J\|_1$ of every twisted state ($k$ and $n-k$ are the same); positive indicates stable. Right: final winding numbers from 100 runs with the same initial conditions for each network; all runs ended in uniform twisted states.}
\label{fig:sel}
\end{figure}

\emph{Selection.} The nearest-neighbour network $J=(1)$ has nine stable twisted states, $k\in\{0,\pm1,\pm2,\pm3,\pm4\}$. Program~\eqref{eq:milp} with $\rho=0.2$, $\varepsilon=0.05$ and $\nu^\dagger=0.3$ returned $J=(-0.0224,-0.0566,-0.0871,-0.1406,0)$ (rounded). With these weights $\mathcal T^\star=\{3,17\}$ is the only stable pair, with margin $0.2$, shift $0.3$, $\mu=0.2001$, and an eigenvalue with real part at least $0.05$ for every other twisted state (Fig.~\ref{fig:sel}, left). As Proposition~\ref{prop:obstr}(a) requires, some of the weights are negative, and in this case all the nonzero ones are. The matched target-only LP, with the same box, shift, target margin and $\ell_1$ objective but without (S3), returned $J=(0,0,-0.124,-0.147,0)$, with $\|J\|_1=0.271$ against $0.307$, and it leaves the pair $\{2,18\}$ stable with margin $0.073$. From the same 100 initial conditions, the selective design reached $\mathcal T^\star$ in all runs (\mainSelPlus{} at $+3$, \mainSelMinus{} at $-3$), the LP design in \mainLPtarget{} (one run ended at $-2$), and the nearest-neighbour ring in none (Fig.~\ref{fig:sel}, right). The LP design also reaches the target almost always, so here selection mainly buys the certificate, at \mainLPcost\% more weight. For $k^\star=5$, $q^\star=\pi/2$ and Proposition~\ref{prop:obstr}(d) gives $\lambda_{10}(q^\star)=0$ for every $J$, so~\eqref{eq:milp} is infeasible for every $\rho>0$.

\emph{Selection sweep.} We solved~\eqref{eq:milp} without (S1) ($\rho=0.1$, $\varepsilon=0.05$, $M=5$, $\mathcal J=[-1,1]^5$, 120\,s limit) for every target $1\le k^\star\le\lfloor(n-1)/2\rfloor$ with $n\in\{12,20,30\}$ and $\alpha\in\{0,0.3,0.8\}$, and simulated each design from 100 initial conditions (Table~\ref{tab:sweep}). HiGHS returned an optimum for \swFeas{} of the \swTot{} targets and proved infeasibility for the rest. Six of these are the $k^\star=n/4$ cases (Proposition~\ref{prop:obstr}(d)). The other four ($n=30$, $k^\star\in\{1,14\}$, $\alpha>0$) are due to the box: for $H_\alpha$ every $g_\ell$ is proportional to $\cos\alpha$, and halving $\rho$ and $\varepsilon$ makes them feasible. With $\rho=\varepsilon=10^{-3}$, the smallest range admitting selection, proved minimal, is $M=3$ for 4 of the 26 targets with $k^\star\neq n/4$, $M=4$ for 18 and $M=5$ for 4, for every $\alpha$. No run ended in another uniform twisted state, because the designs make all of them unstable. The target pair was the most common outcome for \swTop{} of the \swFeas{} designs and was achieved in every run for \swFull{} of them. The misses concentrate near the in-phase and anti-phase states ($k^\star\le2$ or $n/2-k^\star\le2$, with $n\ge20$): median \swEdgeMed\% for these \swEdgeN{} designs, against \swMidMed\% for the others. The matched target-only LP ($\rho=0.1$, same box and objective, no (S3)), simulated from the same initial conditions, met (S3) for \blMeets{} targets, where it returned the selective design. It left another pair stable for \blOther{} targets. For the remaining \blMarg{}, some competitor had zero margin, and a median of \blMargUnl\% of the LP runs did not lock. The LP runs reached $\mathcal T^\star$ in a median of \blMedLP\%, against \blMedSel\% for the selective designs, which did better for \blBetter{} targets and worse for \blWorse{}. In those \blWorse{}, more of its runs ended in nonuniform or unlocked states. Its median $\ell_1$ cost was \blCostMed{} times that of the LP.

\begin{table}[t]
\centering
\caption{Selection sweep ($\rho=0.1$, $\varepsilon=0.05$, $M=5$, 100 runs per design). Feasible: targets for which~\eqref{eq:milp} is feasible. Reached: \% of runs that reached $\mathcal T^\star$, median [min, max] over these targets, for the selective (sel.) and target-only LP designs from the same initial conditions. LP other: LP designs with another stable pair. Non-unif., unl.: mean \% of runs of the selective designs that ended in a nonuniform locked state or did not lock.}
\label{tab:sweep}
\setlength{\tabcolsep}{2.6pt}
\footnotesize
\begin{tabular}{rrcccccc}
\toprule
& & & \multicolumn{2}{c}{reached} & LP & non- & \\
\cmidrule(lr){4-5}
$n$ & $\alpha$ & feasible & sel. & LP & other & unif. & unl. \\
\midrule
12 & 0.0 & 4/5 & 100 [100, 100] & 71 [40, 100] & 0 & 0 & 0 \\
12 & 0.3 & 4/5 & 100 [100, 100] & 72 [41, 100] & 0 & 0 & 0 \\
12 & 0.8 & 4/5 & 94 [87, 100] & 72 [39, 100] & 0 & 0 & 6 \\
20 & 0.0 & 8/9 & 72 [38, 87] & 76 [0, 89] & 8 & 29 & 2 \\
20 & 0.3 & 8/9 & 72 [47, 89] & 79 [0, 87] & 8 & 24 & 5 \\
20 & 0.8 & 8/9 & 99 [40, 100] & 82 [0, 98] & 8 & 5 & 10 \\
30 & 0.0 & 14/14 & 94 [16, 100] & 20 [0, 76] & 14 & 23 & 4 \\
30 & 0.3 & 12/14 & 98 [46, 100] & 41 [0, 78] & 12 & 14 & 2 \\
30 & 0.8 & 12/14 & 93 [35, 100] & 48 [0, 96] & 12 & 14 & 5 \\
\bottomrule
\end{tabular}
\end{table}

\emph{Shape design and its limit.} With $J=(1,0.5)$ fixed, $K=3$, $b=0$ (so no frequency constraint; every twisted state rotates at $\bar\omega$), $\mathcal A_0=[-1,1]^3$, $\rho=0.1$, $\varepsilon=0.05$ and $\ell_1$ objective, the program of Proposition~\ref{prop:shape} returned $a=(0.4897,-0.7651,-0.0692)$, for which $\mathcal T^\star$ is the only stable pair. Yet none of the 100 runs reached $\mathcal T^\star$. All of them settled into nonuniform states (uniformity residual at least \shapeResid{} rad), and each of the final states is linearly stable modulo rotation (its Jacobian, symmetric for odd $H$, has a simple zero eigenvalue and all others below \shapeEig). Here $\Hodd'(0)=-1.25<0$, as Proposition~\ref{prop:obstr}(a) requires for these nonnegative weights.

\begin{figure}[t]
\centering\includegraphics[width=0.92\columnwidth]{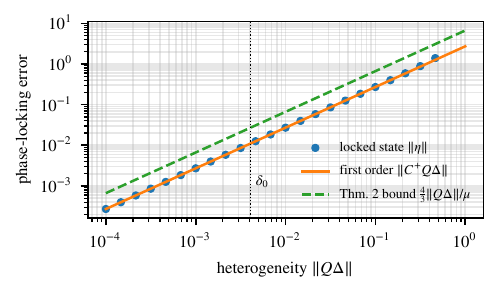}
\caption{Phase-locking error versus heterogeneity for the selective design, with the first-order prediction and the bound of Theorem~\ref{thm:robust} (guaranteed to the left of $\delta_0$).}
\label{fig:robust}
\end{figure}

\emph{Persistence.} Fig.~\ref{fig:robust} uses the selective design ($\rho=0.2$, $\mu=0.2001$, $\|J\|_1=0.307$, $L_2=1$, so $\delta_0=4.08\times10^{-3}$) with $\Delta=A\,d$, where $d$ is a fixed random zero-mean unit vector (NumPy generator, seed 3) and $A$ takes 25 log-spaced values in $[10^{-4},1]$. The locked states were computed via SciPy's MINPACK hybrid method, continuing in $A$. Below $\delta_0$, the error remains below \robRatio{} times the bound of Theorem~\ref{thm:robust}, the first-order prediction $-C^+Q\Delta$ is accurate, and the slowest nontrivial decay rate remains above \robRate, well above $2\rho/3$. Along this direction, the solver converged to stable locked states with residual below $10^{-15}$ up to $\|Q\Delta\|=0.46$, and failed to converge at $0.68$ and $1$. This marks where the solver stopped, not necessarily where the locked state ends. In this example the guarantee holds but is conservative by two orders of magnitude.

\section{Conclusion}
We posed the selection of a twisted mirror pair as a synthesis problem for static circulant weights, with a prescribed frequency, decay margin and competitor threshold, and gave an MILP that solves it exactly. With nonnegative weights and attractive coupling only the in-phase state can be selected, and with first-harmonic coupling on large even rings no twisted state can be selected without interactions beyond second neighbours. If the even part of the coupling has one sign at the target, nonnegative weights bound the margin by a constant times the frequency shift. The designed state persists under constant heterogeneity below an explicit radius. In simulations, the selective designs reached the target pair more often than a target-only LP from the same initial conditions for \blBetter{} of \swFeas{} targets. Nonuniform attractors still appeared for \swAnyNon{} of them, so selection among twisted states does not imply global selection. Certificates or constraints that exclude nonuniform attractors are still missing, and directed circulant networks~\cite{PouradierDuteil2026} and sharper persistence radii are left open.


\begin{thebibliography}{99}
\bibitem{Kuramoto1984} Y. Kuramoto, \emph{Chemical Oscillations, Waves, and Turbulence}. Berlin, Germany: Springer, 1984.
\bibitem{DorflerBullo2014} F. D\"orfler and F. Bullo, ``Synchronization in complex networks of phase oscillators: A survey,'' \emph{Automatica}, vol. 50, no. 6, pp. 1539--1564, 2014.
\bibitem{Ijspeert2008} A. J. Ijspeert, ``Central pattern generators for locomotion control in animals and robots: A review,'' \emph{Neural Netw.}, vol. 21, no. 4, pp. 642--653, 2008.
\bibitem{Sepulchre2008} R. Sepulchre, D. A. Paley, and N. E. Leonard, ``Stabilization of planar collective motion with limited communication,'' \emph{IEEE Trans. Autom. Control}, vol. 53, no. 3, pp. 706--719, 2008.
\bibitem{KazanciErmentrout2007} F. G. Kazanci and B. Ermentrout, ``Pattern formation in an array of oscillators with electrical and chemical coupling,'' \emph{SIAM J. Appl. Math.}, vol. 67, no. 2, pp. 512--529, 2007.
\bibitem{Ermentrout1992} G. B. Ermentrout, ``Stable periodic solutions to discrete and continuum arrays of weakly coupled nonlinear oscillators,'' \emph{SIAM J. Appl. Math.}, vol. 52, no. 6, pp. 1665--1687, 1992.
\bibitem{WileyStrogatzGirvan2006} D. A. Wiley, S. H. Strogatz, and M. Girvan, ``The size of the sync basin,'' \emph{Chaos}, vol. 16, no. 1, Art. no. 015103, 2006.
\bibitem{Girnyk2012} T. Girnyk, M. Hasler, and Y. Maistrenko, ``Multistability of twisted states in non-locally coupled Kuramoto-type models,'' \emph{Chaos}, vol. 22, no. 1, Art. no. 013114, 2012.
\bibitem{MedvedevTang2015} G. S. Medvedev and X. Tang, ``Stability of twisted states in the Kuramoto model on Cayley and random graphs,'' \emph{J. Nonlinear Sci.}, vol. 25, no. 6, pp. 1169--1208, 2015.
\bibitem{Delabays2016} R. Delabays, T. Coletta, and P. Jacquod, ``Multistability of phase-locking and topological winding numbers in locally coupled Kuramoto models on single-loop networks,'' \emph{J. Math. Phys.}, vol. 57, no. 3, Art. no. 032701, 2016.
\bibitem{ErmentroutKopell1994} G. B. Ermentrout and N. Kopell, ``Inhibition-produced patterning in chains of coupled nonlinear oscillators,'' \emph{SIAM J. Appl. Math.}, vol. 54, no. 2, pp. 478--507, 1994.
\bibitem{Sepulchre2007} R. Sepulchre, D. A. Paley, and N. E. Leonard, ``Stabilization of planar collective motion: All-to-all communication,'' \emph{IEEE Trans. Autom. Control}, vol. 52, no. 5, pp. 811--824, 2007.
\bibitem{Kiss2007} I. Z. Kiss, C. G. Rusin, H. Kori, and J. L. Hudson, ``Engineering complex dynamical structures: Sequential patterns and desynchronization,'' \emph{Science}, vol. 316, no. 5833, pp. 1886--1889, 2007.
\bibitem{Orosz2009} G. Orosz, J. Moehlis, and P. Ashwin, ``Designing the dynamics of globally coupled oscillators,'' \emph{Prog. Theor. Phys.}, vol. 122, no. 3, pp. 611--630, 2009.
\bibitem{KimKori2025} S. Kim and H. Kori, ``Multistability and control in ring networks of phase oscillators with frequency heterogeneity and phase lag,'' 2025, \emph{arXiv:2502.10681}.
\bibitem{Yagasaki2026} K. Yagasaki, ``Feedback control of twisted states in the Kuramoto model on nearest neighbor and complete simple graphs,'' 2026, \emph{arXiv:2601.02089}.
\bibitem{PouradierDuteil2026} N. Pouradier Duteil, D. Poyato, and D. N. Reynolds, ``Graph-induced rotational twisted states in systems of identical oscillators,'' 2026, \emph{arXiv:2607.11833}.
\bibitem{Delabays2017} R. Delabays, M. Tyloo, and P. Jacquod, ``The size of the sync basin revisited,'' \emph{Chaos}, vol. 27, no. 10, Art. no. 103109, 2017.
\bibitem{ZhangStrogatz2021} Y. Zhang and S. H. Strogatz, ``Basins with tentacles,'' \emph{Phys. Rev. Lett.}, vol. 127, no. 19, Art. no. 194101, 2021.
\bibitem{Fazlyab2017} M. Fazlyab, F. D\"orfler, and V. M. Preciado, ``Optimal network design for synchronization of coupled oscillators,'' \emph{Automatica}, vol. 84, pp. 181--189, 2017.
\bibitem{Townsend2020} A. Townsend, M. Stillman, and S. H. Strogatz, ``Dense networks that do not synchronize and sparse ones that do,'' \emph{Chaos}, vol. 30, no. 8, Art. no. 083142, 2020.
\bibitem{Yoneda2021} R. Yoneda, T. Tatsukawa, and J.-n. Teramae, ``The lower bound of the network connectivity guaranteeing in-phase synchronization,'' \emph{Chaos}, vol. 31, no. 6, Art. no. 063124, 2021.
\bibitem{BertsimasTsitsiklis1997} D. Bertsimas and J. N. Tsitsiklis, \emph{Introduction to Linear Optimization}. Belmont, MA, USA: Athena Scientific, 1997.
\bibitem{Delabays2019} R. Delabays, P. Jacquod, and F. D\"orfler, ``The Kuramoto model on oriented and signed graphs,'' \emph{SIAM J. Appl. Dyn. Syst.}, vol. 18, no. 1, pp. 458--480, 2019.
\bibitem{BauerFike1960} F. L. Bauer and C. T. Fike, ``Norms and exclusion theorems,'' \emph{Numer. Math.}, vol. 2, no. 1, pp. 137--141, 1960.
\bibitem{HiGHS2018} Q. Huangfu and J. A. J. Hall, ``Parallelizing the dual revised simplex method,'' \emph{Math. Program. Comput.}, vol. 10, no. 1, pp. 119--142, 2018.
\bibitem{SciPy2020} P. Virtanen \emph{et al.}, ``SciPy 1.0: Fundamental algorithms for scientific computing in Python,'' \emph{Nat. Methods}, vol. 17, no. 3, pp. 261--272, 2020.
\end{thebibliography}
\end{document}